\documentclass{article}
\usepackage{fullpage}
\usepackage{graphicx} 
\usepackage{amsfonts}
\usepackage{amsthm}
\usepackage{amsmath}
\usepackage{amssymb}
\usepackage{mathabx}
\usepackage{mathrsfs}
\usepackage{mathptmx}
\usepackage{mathtools}
\usepackage{comment}
\usepackage{enumitem}
\usepackage{hyperref}
\usepackage[capitalise]{cleveref}
\usepackage{xcolor}
\usepackage[
backend=biber,
style=alphabetic,
sorting=nyt,
maxnames=99,
doi=false,
url=false,
isbn=false
]{biblatex}
\usepackage{caption}
\usepackage{tikz}
\usetikzlibrary{decorations.pathreplacing}
\usetikzlibrary{calc,arrows.meta}
\usepackage{bbm}

\newcommand{\Sym}{\mathop{\mathrm{Sym}}}

\newcommand{\PP}{\mathbb{P}}

\newtheorem{theorem}{Theorem}[section]
\newtheorem{lemma}[theorem]{Lemma}

\newtheorem{claim}[theorem]{Claim}
\theoremstyle{definition}

\usepackage{titling}

\newcommand{\neasource}[1]{%
  \begin{tikzpicture}[scale=#1, baseline={(0,0)}] 
    \draw [-{Stealth[scale=#1]}] (-0.05,-0.05) -- (0.25,0.25);
  \end{tikzpicture}%
}

\DeclareRobustCommand{\nea}{%
  \mathchoice
    {\neasource{1.0}} 
    {\neasource{1.0}} 
    {\neasource{0.5}} 
    {\neasource{0.3}} 
}

\newcommand{\nwasource}[1]{%
  \begin{tikzpicture}[scale=#1, baseline={(0,0)}] 
    \draw [-{Stealth[scale=#1]}] (0.25,-0.05) -- (-0.05,0.25);
  \end{tikzpicture}%
}

\DeclareRobustCommand{\nwa}{%
  \mathchoice
    {\nwasource{1.0}} 
    {\nwasource{1.0}} 
    {\nwasource{0.5}} 
    {\nwasource{0.3}} 
}

\newcommand{\seasource}[1]{%
  \begin{tikzpicture}[scale=#1, baseline={(0,0)}] 
    \draw [-{Stealth[scale=#1]}] (-0.05,0.25) -- (0.25,-0.05);
  \end{tikzpicture}%
}

\DeclareRobustCommand{\sea}{%
  \mathchoice
    {\seasource{1.0}} 
    {\seasource{1.0}} 
    {\seasource{0.5}} 
    {\seasource{0.3}} 
}

\newcommand{\swasource}[1]{%
  \begin{tikzpicture}[scale=#1, baseline={(0,0)}] 
    \draw [-{Stealth[scale=#1]}] (0.25,0.25) -- (-0.05,-0.05);
  \end{tikzpicture}%
}

\DeclareRobustCommand{\swa}{%
  \mathchoice
    {\swasource{1.0}} 
    {\swasource{1.0}} 
    {\swasource{0.5}} 
    {\swasource{0.3}} 
}

\newsavebox{\swafig}
\newsavebox{\seafig}
\newsavebox{\nwafig}
\newsavebox{\neafig}

\title{Lower bounds on the growth of the sampling entropy of a permuton}
\thanksmarkseries{alph}
\author{Bowen Li\thanks{University of Illinois Urbana-Champaign, Urbana, Illinois, USA. Email:\texttt{bowenl6@illinois.edu}. Supported by NSF grant RTG DMS-1937241 and UIUC Campus Research Board RB24012.} \and Bal\'azs Maga\thanks{HUN-REN Alfréd Rényi Institute of Mathematics, Budapest, Hungary. Email: \texttt{magab@renyi.hu}. Supported by the NKFIH Grant no. 152535, funded by the Ministry of Innovation and Technology
of Hungary from the National Research, Development and Innovation Fund.}}
\date{}

\begin{document}
\maketitle

\begin{abstract}
For a permuton $\mu$ let $H_n^\alpha(\mu)$ denote the order $\alpha$ Rényi entropy of the sampling distribution of $\mu$ on $n$ points. Answering a question of \cite{maga2026sampling}, we show that $H_n^{\alpha}(\mu)$ is an increasing sequence. Moreover, we give lower bounds on the asymptotic growth depending on the structure of $\mu$: $H_n(\mu)$ grows at least logarithmically for each non-monotone permuton, and the growth is at least linear once either the horizontal or vertical disintegration of $\mu$ has positively many non-Dirac fibers.

\noindent \textbf{Keywords}: permutons, Shannon entropy, Rényi entropy, monotonicity, asymptotic growth
\end{abstract}

\section{Introduction}

A permuton is a probability measure on the unit square with uniform marginals. As established by \cite{HOPPEN201393}, permutons are the natural limit objects of convergent permutation sequences, with convergence defined, as usual in the theory of combinatorial limits, through substructure densities. The theory of permutation limits has found applications in a variety of combinatorial settings \cite{CruDN24, Garbe2024, KraLN24}, while permutons have also become objects of independent interest in probability theory and analysis \cite{BASSINO2022108513,BorgaGwynneSun2025PermutonsMeandersLQG,  GLEBOV2015112,  Jasinska2025,Rahman2019}. For a recent survey, we refer to \cite{borga2026permutons}. The naturalness of permutons is further reflected by the fact that essentially the same objects appear under different names in other areas of mathematics: classically, they are referred to as doubly stochastic measures \cite{HestirWilliams1995}, while in statistics they---or more precisely, their CDFs---are known as (two-dimensional) copulas, for which a largely independent literature has developed (for a fairly recent survey on the copula literature, see \cite{GrosserOkhrin2022}).

Sampling $n$ points independently from a permuton $\mu$ and reading their vertical order from left-to-right, we obtain a random permutation $\pi$ of the set $[n]=\{1, 2, \dots, n\}$, i.e., $\pi\in \Sym(n)$. (Almost surely there is no collision between the coordinates.) This is called the \emph{$\mu$-random permutation} of length $n$, we denote its distribution over $\Sym(n)$ by $\mu^{(n)}$. The probability mass $\mu^{(n)}(\tau)$ for $\tau\in \Sym(n)$ is the \emph{density} of $\tau$ in $\mu$, which we denote by $t(\tau, \mu)$. In \cite{maga2026sampling}, the \emph{sampling entropy sequence} of $\mu$ is introduced as the associated sequence of Shannon entropies, $H_n(\mu):= H(\mu^{(n)})$, and its asymptotic behavior is studied, with distinct growth regimes identified for absolutely continuous permutons and permutons arising from sufficiently regular measure-preserving functions. In the latter case, the limit $\lim_{n\to\infty}H_n(\mu)/n$, called the \emph{catropy} by \cite{borga2026permutons} is shown to be equal to the the Kolmogorov--Sinai entropy of the underlying function. We note conceptual similarity with the entropy of random graphs sampled from a graphon \cite{HatamiNorine2013EntropyRandomFreeGraphons,HatamiJansonSzegedy2018GraphPropertiesGraphLimitsEntropy}.

In this paper, we continue the study of the sampling entropy sequence. We answer an earlier question from \cite{maga2026sampling} concerning its monotonicity, and give some simple lower bounds on its growth rate.

\subsection{The main results}

Probably the simplest question one can ask about $H_n(\mu)$ is whether it is an increasing sequence. While this might look trivial at first sight, we fail to see any obvious reason why this should hold as there is no simple coupling of the distributions $\mu^{(n)}$ and $\mu^{(n+1)}$. In this paper, we provide an affirmative answer, which extends to every
R\'enyi order. (Below, $H_n^\alpha(\mu):=H^\alpha(\mu^{(n)})$
is the associated R\'enyi entropy of order
$\alpha\in[0,\infty]$.)

\begin{theorem}\label{thm:renyi-monotonicity}
For every permuton $\mu$ and every $\alpha\in[0,\infty]$,
the sequence $H_n^\alpha(\mu)$ is nondecreasing. 
\end{theorem}

How fast is the growth of $H_n(\mu)$ then? For the monotone permutons, i.e., the increasing one supported by $\{x=y\}$ and the decreasing one supported by $\{x=1-y\}$, we simply have that $H_n(\mu)$ is identically zero. Our next theorem shows that otherwise $H_n(\mu)$ grows at least logarithmically.  

\begin{theorem}\label{thm:nonmonotone_logarithmic}
If $\mu$ is not monotone,
then
\[
\liminf_{n\to\infty}\frac{H_n(\mu)}{\log n}>0.\]
In particular, for non-monotone $\mu$, $H_n(\mu)\to\infty$.
\end{theorem}

Inspecting some simple examples hints that merely logarithmic growth is quite rare. For example, if a permuton is supported by the graph $\Gamma(f)$ of a measure-preserving, piecewise continuously differentiable function $f$, then by \cite{maga2026sampling}[Theorem~1.2], for these, $H_n(\mu)/n\to \int\log |f'|$, further equal to the Kolmogorov--Sinai entropy, if the derivative is bounded. This establishes linear growth once the derivative of $f$ is distinct from $\pm 1$ anywhere. For measure-preserving $f$, this is equivalent to some horizontal sections of $\Gamma(f)$ consisting of multiple points. It turns out that a positive measure of such nontrivial fibers already imply the linear growth. We formulate our theorem both elementarily and in terms of disintegrations:

\begin{theorem}\label{thm:nonbijection_linear}
Let $\mu$ be such that there is no measure-preserving bijection $f$ defined almost everywhere such that $\mu(\Gamma(f))=1$. Then
\begin{equation} \label{eq:linear_growth}
\liminf_{n\to\infty}\frac{H_n(\mu)}n>0.
\end{equation}
Equivalently, if in one of the measureable disintegrations $(\mu_x)_{x\in [0, 1]}, (\mu^y)_{y\in [0, 1]}$ of $\mu$ is non-Dirac on a positive measure, then \eqref{eq:linear_growth} holds.
\end{theorem}

\paragraph{Independent discovery} 
Theorem \ref{thm:renyi-monotonicity} and its proof were obtained independently by the first author prior to December 15, 2026. While finalizing our manuscript, we became aware of
a manuscript by Schubr \cite{schubr}, produced using
generative AI and made publicly available on that date, which establishes the same majorization result using a closely related argument and, moreover, proves that for every fixed $n$, the Shannon sampling entropy sequence $H_1(\pi),\ldots,H_n(\pi)$ is nondecreasing for every permutation $\pi$ of sufficiently large length. All mathematical results and proofs presented in our paper were developed without the use of generative AI.

\section{Monotonicity of Sampling Entropy}
The monotonicity of sampling entropy will follow from a counting
inequality for finite permutations, comparing the number of occurrences
of a permutation with those of the patterns obtained by deleting one entry.

For $\sigma\in\Sym(m)$ and $S\subseteq[m]$, write $\sigma[S]$
for the pattern induced by the entries of $\sigma$ in the positions
in $S$, obtained by relabelling these entries with $1,\ldots,|S|$
while preserving their relative order. For $1 \leq n \leq m$ and $\pi \in \Sym(n)$, let 
\[
    N_\pi(\sigma)
    :=\bigl|\{S\in\tbinom{[m]}{n}:\sigma[S]=\pi\}\bigr|.
\]
Each such set $S$ is denoted as \textit{an occurrence of $\pi$ in $\sigma$}. Thus $N_\pi(\sigma)$ counts the number of subpattern $\pi$ in permutation $\sigma$. 
If $S=\{s_1<\cdots<s_n\}$, put $S^{-i}:=S\setminus\{s_i\}$.
Similarly, let $\pi^{-i} \in \Sym(n-1)$ be the pattern obtained from $\pi \in \Sym(n)$ by \textit{deleting}
its $i$th entry and relabelling remaining entries in order.

Different  deletion can result in the same pattern. We first characterize when this happens. 

\begin{lemma}\label{lem:equal-deletions}
Let $\pi\in\Sym(n)$ and $1\le i<j\le n$.
We have $\pi^{-i}=\pi^{-j}$ if and only if
$\pi(i),\ldots,\pi(j)$ are consecutive integers in increasing or
decreasing order.
In particular, for every $\tau \in \operatorname{Sym}(n-1)$, the set $\left\{i \in[n]: \pi^{-i}=\tau\right\}$ is either empty or an interval.

\end{lemma}

\begin{proof}
$\pi(i), \dots, \pi(j)$ being consecutive integers implies $\pi^{-i}=\pi^{-j}$ immediately. For the converse, suppose that $\pi^{-i}=\pi^{-j}$. For $i\le r<j$, the entries
$\pi(r)$ and $\pi(r+1)$ occupy position $r$ after deleting positions
$j$ and $i$, respectively. Replacing the surviving entries by their new relative
order decreases each value by either $0$ or $1$.
Since $\pi(r)\ne\pi(r+1)$, equality of the two deletion patterns
therefore gives $|\pi(r+1)-\pi(r)|=1$.
These successive differences cannot change sign without repeating
a value. Hence $\pi(i),\ldots,\pi(j)$ are consecutive integers in
increasing or decreasing order.
\end{proof}

We now state the new counting inequality. 

\begin{lemma}\label{lem:pattern-counting}
Let $m\ge n\ge2$, $\sigma\in\Sym(m)$ and $\pi\in\Sym(n)$.
If $N_\pi(\sigma)>0$, then
\begin{equation}\label{eq:pattern-counting}
    N_\pi(\sigma)\sum_{i=1}^n\frac{1}{N_{\pi^{-i}}(\sigma)}
    \le m.
\end{equation}
\end{lemma}

\begin{proof}
Let $\mathcal F$ be the family of occurrences of $\pi$ in $\sigma$,
so $|\mathcal F|=N_\pi(\sigma)>0$. Moreover, deleting the $i$th entry from any member of $\mathcal{F}$ shows that $N_{\pi^{-i}}(\sigma) > 0$ for every $i \in [n]$.

To account for repeated deletion patterns, partition $[n]$ into
classes according to the patterns $\pi^{-i}$, and denote this
partition by $\mathcal P$. For $B\in\mathcal P$, let $\tau_B$ be the common pattern
$\pi^{-i}$ for $i\in B$.
By Lemma~\ref{lem:equal-deletions}, each class is an interval.

\begin{claim}\label{claim:replacement}
Fix $S=\{s_1<\cdots<s_n\}\in\mathcal F$, $x\in[m]$,
and $i,j\in[n]$.
If both $S^{-i}\cup\{x\}$ and $S^{-j}\cup\{x\}$
are occurrences of $\pi$, then $\pi^{-i}=\pi^{-j}$.
In other words, for fixed $x\in[m]$, there is at most one class $B_x\in\mathcal{P}$ such that $S^{-i}\cup\{x\}$ can be an occurrence of $\pi$ for $i\in B_x$.
\end{claim}
We first show how Claim~\ref{claim:replacement} helps finish the proof. For each $(n-1)$-set $T \subseteq [m]$, let $d(T)$ be the number of members of $\mathcal{F}$ containing $T$. We will use Claim~\ref{claim:replacement} to prove that, for every $S \in \mathcal{F}$, we have 
\begin{equation}\label{eq:replacement-count}
    \sum_{B\in\mathcal P}\frac{1}{|B|}
    \sum_{i\in B}d(S^{-i})\le m.
\end{equation}
Indeed, by the definition of $d$ and exchanging sums, we obtain (using Claim~\ref{claim:replacement} in the second equation, denoting by $\mathcal{I}\subseteq[n]$ the set of $x$s for which the proposed $B_x$ actually exists)
\begin{align*}
     \sum_{B\in\mathcal P}\frac{1}{|B|}
    \sum_{i\in B}d(S^{-i}) = \sum_{x=1}^{m}\sum_{B\in\mathcal{P}}\frac{1}{|B|}\sum_{i\in B}\mathbf{1}_{\{S^{-i}\cup \{x\}\in \mathcal{F}\}}=\sum_{x\in\mathcal{I}}\frac{1}{|B_x|}\sum_{i\in B_x}\mathbf{1}_{\{S^{-i}\cup \{x\}\in \mathcal{F}\}}\leq \sum_{x=1}^{m}1=m.
\end{align*}

Second, we relate
\eqref{eq:replacement-count} to the occurrence counts
$N_{\tau_B}(\sigma)$.
For each $B \in \mathcal{P}$, every member of $\mathcal{F}$ has exactly $|B|$ deletions with pattern $\tau_B$. Hence, we have 
\[
    \sum_{\substack{T\in\binom{[m]}{n-1}\\
                    \sigma[T]=\tau_B}}d(T)
    =|B|\,|\mathcal F|.
\]
There are $N_{\tau_B}(\sigma)$ sets in this sum. By Cauchy-Schwarz, we obtain
\[
    \frac{|B|^2|\mathcal F|^2}{N_{\tau_B}(\sigma)}
    \le
    \sum_{\substack{T\in\binom{[m]}{n-1}\\
                    \sigma[T]=\tau_B}}d(T)^2
    =
    \sum_{S\in\mathcal F}\sum_{i\in B}d(S^{-i}).
\]
The last equality holds because each set $T$ occurs as a deletion of exactly $d(T)$ members of $\mathcal{F}$. 
Dividing by $|B|$, summing over the classes, and
applying~\eqref{eq:replacement-count}, we obtain
\[
\begin{aligned}
    |\mathcal F|^2
    \sum_{i=1}^n\frac{1}{N_{\pi^{-i}}(\sigma)}
    &\le
    \sum_{S\in\mathcal F}
    \sum_{B\in\mathcal P}\frac{1}{|B|}
    \sum_{i\in B}d(S^{-i})\\
    &\le m|\mathcal F|.
\end{aligned}
\]
Dividing by $|\mathcal F|>0$ gives the desired inequality.

\begin{proof}[Proof of Claim~\ref{claim:replacement}]
If $x\in S$, both replacements can have $n$ elements only if
$s_i=s_j=x$, in which case the conclusion is immediate.
We may therefore suppose that $x\notin S$.

Let
\[
    S':=S^{-i}\cup\{x\},
    \qquad
    S'':=S^{-j}\cup\{x\}.
\]
By assumption, both sets induce $\pi$.
Suppose, for a contradiction, that $\pi^{-i}\ne\pi^{-j}$.

Let $k$ be the position of $x$ in the increasing listing of $S'$.
Deleting $x$ from $S'$ leaves $S^{-i}$, so
$\pi^{-k}=\pi^{-i}$.
By Lemma~\ref{lem:equal-deletions}, every index between $i$
and $k$ gives this same deletion pattern.
Thus $j$ lies outside that interval.

Replacing $s_i$ by $x$ changes positions only between $i$
and $k$, so $s_j$ retains position $j$ in $S'$.
The same argument applied to $S''$ shows that $s_i$ retains
position $i$ there.
Consequently, deleting $s_j$ from $S'$ and $s_i$ from $S''$
gives the same set:
\[
    S'\setminus\{s_j\}
    =S''\setminus\{s_i\}
    =(S\setminus\{s_i,s_j\})\cup\{x\}.
\]
Since both $S'$ and $S''$ induce $\pi$, this set has pattern
both $\pi^{-j}$ and $\pi^{-i}$, a contradiction.
\end{proof}
As we have already discussed, Claim~\ref{claim:replacement} completes the proof of Lemma \ref{lem:pattern-counting}.
\end{proof}

We will prove Theorem 1.1 from the following lemma, which shows that for every fixed $r$, the sum of the $r$ largest patttern probaiblities is on-increasing as sample size increases. 
In particular, the number of patterns with positive probability is
non-decreasing.

\begin{lemma}\label{lem:largest-pattern-probabilities}
Let $\mu$ be a permuton. For each $n\ge1$, arrange the probabilities
$t(\pi,\mu)$, $\pi\in\Sym(n)$, in nonincreasing order as
\[
    p_{n,1}\ge p_{n,2}\ge\cdots\ge p_{n,n!},
\]
and put $p_{n,j}=0$ for $j>n!$.
Then, for every $n\ge2$, the distribution $\mu^{(n)}$
is \emph{majorized by} $\mu^{(n-1)}$, meaning that
\[
    \sum_{j=1}^r p_{n,j}
    \le
    \sum_{j=1}^r p_{n-1,j}
    \qquad\text{for every integer }r\ge1.
\]
\end{lemma}

\begin{proof}
Fix $n\ge2$. For $\pi\in\Sym(n)$ and $\tau\in\Sym(n-1)$, write
$p_\pi=t(\pi,\mu)$ and $q_\tau=t(\tau,\mu)$.
Deleting a uniformly chosen point from an $n$-point sample
leaves an $(n-1)$-point sample. Hence,
\begin{equation}\label{eq:renyi-deletion-consistency}
    q_\tau
    =\frac1n\sum_{\pi\in\Sym(n)}p_\pi
      \bigl|\{i\in[n]:\pi^{-i}=\tau\}\bigr|.
\end{equation}
In particular, if $p_\pi>0$, then $q_{\pi^{-i}}>0$ for every $i\in[n]$.
We will use Lemma~\ref{lem:pattern-counting} to prove the following claim.

\begin{claim}\label{claim:permuton-counting}
For every $\pi\in\Sym(n)$ with $p_\pi>0$, we have
\[
    \frac{p_\pi}{n}\sum_{i=1}^n\frac1{q_{\pi^{-i}}}\le1.
\]
\end{claim}

We first show how Claim~\ref{claim:permuton-counting} helps finish the proof.
The assertion is immediate for $r\ge(n-1)!$, since the right-hand
side is $1$. We may therefore assume that $1\le r<(n-1)!$.
Let $\mathcal A\subseteq\Sym(n)$ consist of $r$ patterns with the
largest probabilities. For each $\tau$ with $q_\tau>0$, put
\[
    c_\tau
    :=\frac1{nq_\tau}\sum_{\pi\in\mathcal A}p_\pi
      \bigl|\{i\in[n]:\pi^{-i}=\tau\}\bigr|.
\]
In other words, $c_\tau$ is the conditional probability that the original pattern belongs to $\mathscr{A}$, given that the pattern obtained after deletion is $\tau$. 
By~\eqref{eq:renyi-deletion-consistency}, we have $0\le c_\tau\le1$.
Moreover, Claim~\ref{claim:permuton-counting} gives
\[
    \sum_{\tau:q_\tau>0}c_\tau
    =\sum_{\substack{\pi\in\mathcal A\\p_\pi>0}}
      \frac{p_\pi}{n}\sum_{i=1}^n\frac1{q_{\pi^{-i}}}
    \le|\mathcal A|=r.
\]
Consequently,
\[
    \sum_{j=1}^r p_{n,j}
    =\sum_{\pi\in\mathcal A}p_\pi
    =\sum_{\tau:q_\tau>0}c_\tau q_\tau
    \le\sum_{j=1}^r p_{n-1,j}.
\]
The last inequality holds because coefficients in $[0,1]$ with
total at most $r$ give a weighted sum at most the sum of the
$r$ largest probabilities.

\begin{proof}[Proof of Claim~\ref{claim:permuton-counting}]
 Take a sequence of permutations, $\sigma_m\in \Sym(m)$ with $\sigma_m\to \mu$, and let
$$p_\pi^m=\frac{N_\pi(\sigma_m)}{\binom{m}{n}}=p_\pi+o(1), \qquad q_{\pi^{-i}}^m=\frac{N_{\pi^{-i}}(\sigma_m)}{\binom{m}{n-1}}=q_{\pi^{-i}}+o(1) \quad (i=1, 2, \dots, n).$$
Now Lemma~\ref{lem:pattern-counting} gives
\[
    \frac{p_{\pi}^m}n\sum_{i=1}^n
    \frac{1}{q_{\pi^{-i}}^m}
    =\frac{N_\pi(\sigma_m)}{m-n+1}
      \sum_{i=1}^n\frac1{N_{\pi^{-i}}(\sigma_m)}
    \le\frac{m}{m-n+1}.
\]
Letting $m\to\infty$ proves the claim.
\end{proof}
\end{proof}
\begin{proof}[Proof of Theorem~\ref{thm:renyi-monotonicity}]
For $n\ge2$, Lemma~\ref{lem:largest-pattern-probabilities} says that
the pattern distribution on $n$ points is majorized by that on
$n-1$ points, after adding zeros to the latter. Since R\'enyi entropy
is larger for a majorized probability vector
\cite[Appendix~F.3.a, p.~562]{MarshallOlkinArnold2011}, we obtain
$H_n^\alpha(\mu)\ge H_{n-1}^\alpha(\mu)$ for $0<\alpha<\infty$.
The cases $\alpha=0$ and $\alpha=\infty$ follow by continuity.
\end{proof}

\section{Growth rate of $H_n$}

\begin{proof}[Proof of \Cref{thm:nonmonotone_logarithmic}]

For \(z=(x,y)\in(0,1)^2\), denote by 
$R_{\swa}(z), R_{\sea}(z), R_{\nwa}(z), R_{\nea}(z)$ the four minimal axis-aligned rectangles determined by the sides of the unit square and the horizontal and vertical lines through $z$.

\sbox{\swafig}{\small$\scriptstyle\swa$}
\sbox{\seafig}{\small$\scriptstyle\sea$}
\sbox{\nwafig}{\small$\scriptstyle\nwa$}
\sbox{\neafig}{\small$\scriptstyle\nea$}
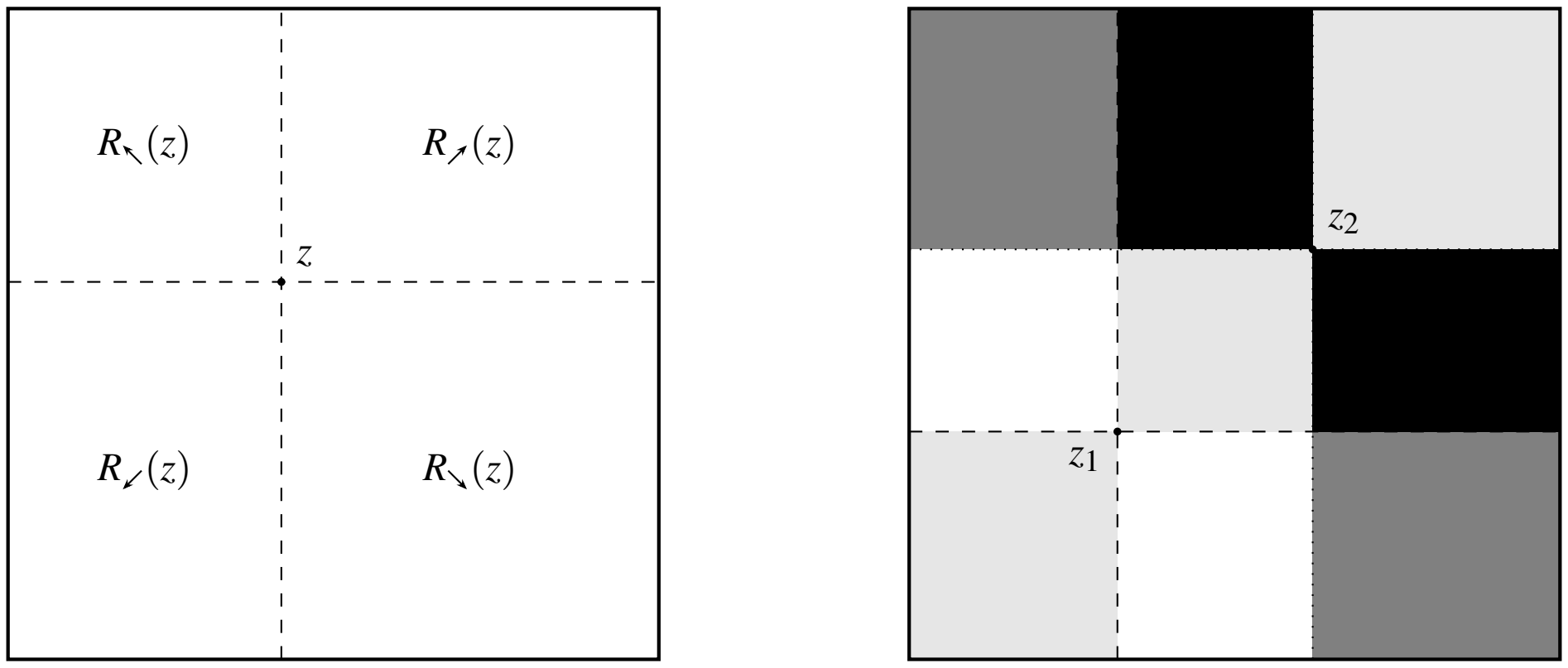
\begin{figure}[h!]
\centering
\begin{tikzpicture}[x=5.2cm,y=5.2cm, every node/.style={font=\small}]

\begin{scope}
  \def\xa{0.42}
  \def\ya{0.58}

  \draw[thick] (0,0) rectangle (1,1);
  \draw[dashed] (\xa,0) -- (\xa,1);
  \draw[dashed] (0,\ya) -- (1,\ya);

  \fill (\xa,\ya) circle (0.9pt);
  \node[above right] at (\xa,\ya) {$z$};

\node at (0.21,0.29) {$R_{\usebox{\swafig}}(z)$};
\node at (0.71,0.29) {$R_{\usebox{\seafig}}(z)$};
\node at (0.21,0.79) {$R_{\usebox{\nwafig}}(z)$};
\node at (0.71,0.79) {$R_{\usebox{\neafig}}(z)$};

\end{scope}

\begin{scope}[xshift=7.2cm]
  \def\xone{0.32}
  \def\yone{0.35}
  \def\xtwo{0.62}
  \def\ytwo{0.63}

  %

  \fill[gray!20] (0,0) rectangle (\xone,\yone);      
  \fill[gray!20] (\xone,\yone) rectangle (\xtwo,\ytwo); 
  \fill[gray!20] (\xtwo,\ytwo) rectangle (1,1);      
  \fill[gray!100] (0,\ytwo) rectangle (\xone,1);      
  \fill[gray!100] (\xtwo,0) rectangle (1,\yone);      

  \fill[black] (\xtwo,\yone) rectangle (1,\ytwo);    
  \fill[black] (\xone,\ytwo) rectangle (\xtwo,1);    

  \draw[thick] (0,0) rectangle (1,1);

  \draw[dashed] (\xone,0) -- (\xone,1);
  \draw[dashed] (0,\yone) -- (1,\yone);

  \draw[dotted] (\xtwo,0) -- (\xtwo,1);
  \draw[dotted] (0,\ytwo) -- (1,\ytwo);

  \fill (\xone,\yone) circle (0.9pt);
  \fill (\xtwo,\ytwo) circle (0.9pt);

  \node[below left]  at (\xone,\yone) {$z_1$};
  \node[above right] at (\xtwo,\ytwo) {$z_2$};

\end{scope}

\end{tikzpicture}
\caption{\small{On the left, the rectangles $R_{\swa}(z), R_{\sea}(z), R_{\nwa}(z), R_{\nea}(z)$ are shown. On the right, $R_{\swa}(z_1)\cup R_{\nea}(z_1)$ (light gray) and $R_{\sea}(z_2)\cup R_{\nwa}(z_2)$ (dark gray) is displayed, their intersection is colored black, as relevant in the proof of Claim \ref{claim:S_1_or_S_2_empty}.}} \label{fig:quadrants}
\end{figure}

Let $q_*(z)=\mu(R_*(z))$ for $*\in \{\swa, \sea, \nwa, \nea\}$. Since \(\mu\) has uniform marginals,
\begin{align*}
q_{\swa}(z)+q_{\nwa}(z)=x,
\qquad
q_{\sea}(z)+q_{\nea}(z)=1-x, \\
q_{\swa}(z)+q_{\sea}(z)=y,
\qquad
q_{\nwa}(z)+q_{\nea}(z)=1-y.
\end{align*}
Thus
\[
Q(z)=\begin{pmatrix}
q_{\swa}(z)&q_{\sea}(z)\\
q_{\nwa}(z)&q_{\nea}(z)
\end{pmatrix}
\]
is a matrix with positive column and row sums, implying that at least 2 entries of $Q(z)$ are positive. If exactly 2 of them are positive, they are either the diagonal or the antidiagonal elements. Denote the corresponding sets of $z$s respectively by $S_1, S_2$.

\begin{claim} \label{claim:S_1_or_S_2_empty}
    $S_1$ or $S_2$ is empty.
\end{claim}

\begin{proof}[Proof of Claim \ref{claim:S_1_or_S_2_empty}]
    Take distinct $z_1, z_2$ and assume for contradiction $z_i\in S_i$. Then we have
    $$\mathrm{supp} \mu \subseteq \big(R_{\swa}(z_1)\cup R_{\nea}(z_1)\big) \cap \big(R_{\sea}(z_2)\cup R_{\nwa}(z_2)\big).$$
    By trivial geometry, either the $x$ or the $y$ projection of this intersection is bounded away from 0 or from 1 (depending on the relative geometry of $z_1, z_2$, see Figure \ref{fig:quadrants} for one of the realizations), contradicting that $\mu$ has uniform marginals.
\end{proof}

\begin{claim} \label{claim:3_pos_quadrants}
For a non-monotone permuton $\mu$,
    $$\mu(\{z:Q(z)\ \text{has at least 3 positive entries}\})>0.$$
\end{claim}

\begin{proof}[Proof of Claim \ref{claim:3_pos_quadrants}]
Otherwise $\mu(S_1\cup S_2)=1$. However, one of them is empty, hence say $\mu(S_1)=1$ (the other case is analogous). Thus sampling $z_1, z_2$ independently from $\mu$, $z_2\in R_{\swa}(z_1)\cup R_{\nea}(z_1)$ almost surely, thus they determine a pattern 12. Thus $t(12, \mu)=1$, hence $\mu$ is monotone increasing, a contradiction.
\end{proof}

We now exploit the claim quantitatively. We know that for a set of $z$s with $\mu$-positive measure,
$$q_{\swa}(z), q_{\nwa}(z)>0 \text{ or } q_{\sea}(z), q_{\nea}(z)>0.$$
One of these choices hence also hold on positive measure, and by symmetry, we can assume that it is the first one. Then by continuity, for small enough $\delta$ there exists a set $A$ such that $\mu(A)>0$ and for $z\in A$ we have
$q_{\swa}(z), q_{\nwa}(z)>\delta.$

Take now $z=(x, y)\in A$. Sample $n$ points, $Z_1, \dots, Z_n$ from $\mu$, and let their respective ranks in the $x$-ordering of the sample be $I_1, \dots, I_n$. Moreover, denote the resulting pattern by $\pi_n$, and let $K$ be the number of sample points falling into $R_{\swa}(Z_1)$, distinct from $Z_1$. Observe that conditioning on $I_1=i$, $\pi_n$ determines $K$,
$$K=\#\{j<i:\pi_n(j)<\pi_n(i).$$
Thus
$H(\pi_n|I_1=i)\geq H(K|I_1=i),$
it suffices to estimate the latter from below. We will also condition on $Z_1=z=(x,y)$: the idea is that for typical $i$ and $z$, we can guarantee the intended logarithmic growth and then capitalize on the concavity of the Shannon entropy.

We have 
$$K\sim \mathrm{Binom}\left(i-1, \frac{q_{\swa}(z)}{x}\right).$$
Once $z\in A$, we know that this success probability
$$p(z)=\frac{q_{\swa}(z)}{x}\in [\delta, 1-\delta].$$
With the success probability adhering to these uniform bounds, we now that
$$H(K|I_1=i, Z_1=z)\geq \frac{1}{2}\log(i-1)-C_{\delta}$$
for some constant $C_\delta$.

This gives a good lower bound on the entropy once $i$ is large. This happens with substantial probability once $z\in A$, as $I_1-1\sim \mathrm{Binom}(n-1, x)$. Thus
$$\PP(I_1\geq \delta n|Z_1=z)=1-o(1).$$
Consequently, 
$$\PP(Z_1\in A, I_1\geq \delta n)=\mu(A)-o(1).$$

Hence by conditioning
$$H(\pi_n)\geq H(\pi_n|I_1, Z_1)\geq H(K|I_1, Z_1)\geq \PP(Z_1\in A, I_1\geq \delta n)\left(\frac{1}{2}\log n - C_\delta'\right)$$
with some modified constant $C_\delta'$.
Consequently,
$$\liminf \frac{H_n(\mu)}{\log n}\geq \frac{\mu(A)}{2}>0.$$
 \end{proof}

\begin{proof}[Proof of \Cref{thm:nonbijection_linear}]

By symmetry, we might assume that
\[
E_0:=\{x:\mu_x\text{ is not a Dirac measure}\}
\]
has positive Lebesgue measure. By a countability argument and continuity of measures, we can pick rational numbers $a<b$, such that for a measurable set $E\subseteq [0, 1]$ with $\lambda(E)>0$ and some $r>0$,
$$\mu_x([0, a]), \mu_x([b, 1])>r$$
for every $x\in E$.

Sample again points $Z_1, Z_2, \dots, Z_n$ independently from $\mu$, let $Z_i=(X_i, Y_i)$, and denote by $\pi_n$ the pattern they determine. The idea is that once $Y_1\in (a, b)$, $H(\pi_n|X_1=x_1, \dots, X_n=x_n)$ contains a positive scalar contribution for each $x_i\in E$ (coming from the fact that $Y_i$ can fall on either side of $Y_1$), which adds up to a linear entropy in $n$.

To formalize this idea, let 
$$D_i=\mathbf{1}_{Y_i\notin (a, b)}, \quad S_i=\mathbf{1}_{Y_i\geq b}.$$
The key observation is that once $Y_1\in (a, b)$, $\pi_n$ together with $X_1, \dots, X_n, D_2, \dots, D_n$ determines $S_2, \dots, S_n$: $S_i=1$ if and only if $D_i=1$ and $Y_i>Y_1$, which can be read from the permutation $\pi_n$.

Thus
\begin{equation}\label{eq:conditioning}
H(\pi_n|X_1, \dots, X_n,  D_2, \dots, D_n, Y_1\in(a, b))\geq H(S_2, \dots, S_{n}|X_1, \dots, X_n,  D_2, \dots, D_n, Y_1\in(a,b)).
\end{equation}
Conditioned on $X_1, \dots, X_n$, the $S_i$ variables are independent, thus this conditional entropy can be decomposed into a sum, which by further independences is simply
\begin{equation}\label{eq:decompose} H(S_2, \dots, S_{n}|X_1, \dots, X_n, D_2, \dots, D_n, Y_1\in(a,b))=\sum_{i=2}^{n}H(S_i|X_i, D_i).
\end{equation}
Note that for $x_i\in E$, we have
$$r\leq \PP(S_i=0|X_i=x_i, D_i=1)\leq 1-r,$$
which converts by concavity into
$$H(S_i|X_i, D_i)\geq h(r)\PP(X_i\in E, D_i=1)\geq 2rh(r)\lambda(E),$$
where
$$h(r)=-r\log r - (1-r)\log(1-r).$$
Plugging this back into \eqref{eq:decompose}, and then into \eqref{eq:conditioning}, we find again by concavity that
$$H_n(\mu)=H(\pi_n)\geq 2\PP(Y_1\in(a, b))(n-1)rh(r)\lambda(E).$$
By uniform marginals, $\PP(Y_1\in(a, b))=b-a$. Thus
$$
\liminf_{n\to\infty}\frac{H_n(\mu)}n
\ge
2(b-a)rh(r)\lambda(E)>0.
$$
This concludes the proof. \end{proof}

\subsection*{AI disclosure} ChatGPT (GPT-6) was used for polishing the text, proofreading the essentially finished manuscript, and generating TikZ code for the figure following the authors' specifications.

\printbibliography

@article{CruDN24,
  author  = {Crudele, Gabriel and Dukes, Peter and Noel, Jonathan A.},
  title   = {Six permutation patterns force quasirandomness},
  journal = {Discrete Analysis},
  year    = {2024},
  note    = {Article no. 8, 26 pp.},
  doi     = {10.19086/da.122973}
}

@article{Garbe2024,
  author  = {Garbe, Frederik and Hladk{\'y}, Jan and Kun, G{\'a}bor
             and Pek{\'a}rkov{\'a}, Krist{\'y}na},
  title   = {On pattern-avoiding permutons},
  journal = {Random Structures \& Algorithms},
  year    = {2024},
  volume  = {65},
  number  = {1},
  pages   = {46--60},
  doi     = {10.1002/rsa.21208}
}

@misc{KraLN24,
  author      = {Kr{\'a}{\v{l}}, Daniel and Lee, Jae-baek
                 and Noel, Jonathan A.},
  title       = {Forcing quasirandomness with 4-point permutations},
  year        = {2024},
  eprint      = {2407.06869},
  eprinttype  = {arxiv},
  eprintclass = {math.CO}
}

@book{MarshallOlkinArnold2011,
  author    = {Marshall, Albert W. and Olkin, Ingram and Arnold, Barry C.},
  title     = {Inequalities: Theory of Majorization and Its Applications},
  edition   = {2},
  publisher = {Springer},
  year      = {2011},
  doi       = {10.1007/978-0-387-68276-1}
}

@article{HOPPEN201393,
title = {Limits of permutation sequences},
journal = {Journal of Combinatorial Theory, Series B},
volume = {103},
number = {1},
pages = {93-113},
year = {2013},
issn = {0095-8956},
doi = {https://doi.org/10.1016/j.jctb.2012.09.003},
url = {https://www.sciencedirect.com/science/article/pii/S0095895612000706},
author = {Carlos Hoppen and Yoshiharu Kohayakawa and Carlos Gustavo Moreira and Balázs Ráth and Rudini {Menezes Sampaio}}
}

@article{BASSINO2022108513,
title = {Scaling limits of permutation classes with a finite specification: A dichotomy},
journal = {Advances in Mathematics},
volume = {405},
pages = {108513},
year = {2022},
issn = {0001-8708},
doi = {https://doi.org/10.1016/j.aim.2022.108513},
url = {https://www.sciencedirect.com/science/article/pii/S0001870822003309},
author = {Frédérique Bassino and Mathilde Bouvel and Valentin Féray and Lucas Gerin and Mickaël Maazoun and Adeline Pierrot}
}

@article{GLEBOV2015112,
title = {Finitely forcible graphons and permutons},
journal = {Journal of Combinatorial Theory, Series B},
volume = {110},
pages = {112-135},
year = {2015},
issn = {0095-8956},
doi = {https://doi.org/10.1016/j.jctb.2014.07.007},
url = {https://www.sciencedirect.com/science/article/pii/S0095895614000951},
author = {Roman Glebov and Andrzej Grzesik and Tereza Klimošová and Daniel Král'}
}

@article{maga2026sampling,
  author    = {Maga, Bal{\'a}zs},
  title     = {On the sampling entropy of permutons},
  journal   = {Random Structures \& Algorithms},
  volume    = {68},
  number    = {4},
  pages     = {e70086},
  year      = {2026},
  doi       = {10.1002/rsa.70086},
  url       = {https://onlinelibrary.wiley.com/doi/10.1002/rsa.70086}
}

@article{HatamiNorine2013EntropyRandomFreeGraphons,
  author  = {Hatami, Hamed and Norine, Serguei},
  title   = {The Entropy of Random-Free Graphons and Properties},
  journal = {Combinatorics, Probability and Computing},
  year    = {2013},
  volume  = {22},
  number  = {4},
  pages   = {517--526},
  doi     = {10.1017/S0963548313000175},
}

@article{HatamiJansonSzegedy2018GraphPropertiesGraphLimitsEntropy,
  author  = {Hatami, Hamed and Janson, Svante and Szegedy, Bal\'azs},
  title   = {Graph properties, graph limits, and entropy},
  journal = {Journal of Graph Theory},
  year    = {2018},
  volume  = {87},
  number  = {2},
  pages   = {208--229},
  doi     = {10.1002/jgt.22152},
}

@article{BorgaGwynneSun2025PermutonsMeandersLQG,
  author  = {Borga, Jacopo and Gwynne, Ewain and Sun, Xin},
  title   = {Permutons, meanders, and {SLE}-decorated {Liouville} quantum gravity},
  journal = {Journal of the European Mathematical Society},
  year    = {2025},
  note    = {Published online first},
  doi     = {10.4171/JEMS/1646}
}

@article{Rahman2019,
  author = {Rahman, M. and Vir{\'a}g, B. and Vizer, M.},
  title = {Geometry of Permutation Limits},
  journal = {Combinatorica},
  year = {2019},
  volume = {39},
  number = {4},
  pages = {933--960},
  doi = {10.1007/s00493-019-3817-6},
  url = {https://doi.org/10.1007/s00493-019-3817-6},
  issn = {1439-6912},
}

@article{Jasinska2025,
  author = {Jasińska, J. and Ráth, B.},
  title = {Permuton limit of a generalization of the Mallows and k-card-minimum models},
  journal = {Electronic Communications in Probability},
  year = {2025},
  volume = {30},
  doi = {10.1214/25-ECP670},
}

@article{GrosserOkhrin2022,
  author  = {Gr{\"o}{\ss}er, Joshua and Okhrin, Ostap},
  title   = {Copulae: An overview and recent developments},
  journal = {WIREs Computational Statistics},
  volume  = {14},
  number  = {3},
  pages   = {e1557},
  year    = {2022},
  doi     = {10.1002/wics.1557}
}

@article{HestirWilliams1995,
  author  = {Hestir, Kevin and Williams, Stanley C.},
  title   = {Supports of Doubly Stochastic Measures},
  journal = {Bernoulli},
  volume  = {1},
  number  = {3},
  pages   = {217--243},
  year    = {1995},
  doi     = {10.3150/bj/1193667816}
}

@misc{borga2026permutons,
  title={Permutons}, 
  author={Jacopo Borga and Valentin Féray and Peter Winkler},
  year={2026},
  eprint={2611.12104},
  archivePrefix={arXiv},
  primaryClass={math.CO},
  url={https://arxiv.org/abs/2611.12104}, 
}

@misc{schubr,
  title = {Monotonicity of sampling entropy for permutations and permutons},
  author = {Scott Schubr},
  year = {2026},
  month = dec,
  version = {3},
  howpublished = {Luminary Research Archive},
  publisher = {Luminary Oddities},
  note = {Preprint, edition 3},
  url = {https://research.luminaryoddities.org/sampling-entropy-permutations-permutons-maga-conjecture/v/3},
  doi = {10.5281/zenodo.25312065}
}

\end{document}